\documentclass[12pt]{amsart}
\usepackage[dvipsnames]{xcolor}
\usepackage{epsfig,amsmath}
\usepackage[normalem]{ulem}
\usepackage{esint,amssymb,mathrsfs,bm}
\usepackage{enumitem}
\usepackage{mathtools,comment}
\usepackage{scalerel,accents}
\usepackage{tikz}
\usepackage{hyperref}

\allowdisplaybreaks[2]

\hypersetup{
  colorlinks=true,
  citecolor=blue,
  urlcolor=blue,
  pdftitle={An L2 Michael-Simon inequality in manifolds with nonnegative Ricci curvature}
}

\numberwithin{equation}{section}
\theoremstyle{definition}
\newtheorem{Thm}[equation]{Theorem}
\newtheorem{Cor}[equation]{Corollary}

\newtheorem{Lem}[equation]{Lemma}

\newtheorem{Rem}[equation]{Remark}
\newtheorem{Pro}[equation]{Proposition}

\newcommand{\Vol}{{\text{Vol}}}

\newcommand{\diam}{{\text{diam}}}

\newcommand{\N}{\ensuremath{\mathbb{N}}}

\newcommand{\R}{\ensuremath{\mathbb{R}}}

\newcommand{\Z}{\ensuremath{\mathbb{Z}}}

\newcommand{\ba}{\begin{align*}}
\newcommand{\ea}{\end{align*}}

\DeclareMathOperator{\Hess}{Hess}

\newcommand{\dd}{\mathsf{d}}

\newcommand{\veps}{\varepsilon}

\DeclareMathOperator{\Ric}{Ric}

\newcommand{\inner}[2]{\langle #1, #2 \rangle}
\newcommand{\mrestr}{\mathbin{\vrule height 1.6ex depth 0pt width
  0.13ex\vrule height 0.13ex depth 0pt width 1.3ex}}

\DeclareMathOperator{\AVR}{AVR}
\DeclareMathOperator{\Per}{Per}

\newcommand{\abs}[1]{\lvert#1\rvert}

\title[$L^2$ Michael--Simon inequality]
  {An $L^2$ Michael--Simon inequality in manifolds with nonnegative Ricci curvature}
\author{Qin Deng}
\address{\parbox{\linewidth}{Bocconi University, Department of Decision Sciences.\\
	Via Roentgen 1,
	20136 Milano -- Italy\\[-4pt]\phantom{a}}}
\email{qin.deng@unibocconi.it}
\date{}

\begin{document}
\begin{abstract}
We prove an $L^2$ Michael--Simon Sobolev inequality for closed hypersurfaces in manifolds with nonnegative Ricci curvature and positive asymptotic volume ratio. Our argument is based on partial balayage of the area measure of the hypersurface. As applications, we obtain an upper bound on the maximal existence time of smooth mean curvature flow in terms of the initial area, and an extension of Topping's intrinsic diameter bound.
\end{abstract}

\maketitle

\tableofcontents

\section{Introduction}

For $n \ge 2$, let $\Sigma^n$ be a smooth, compact, and connected embedded hypersurface without boundary in
a connected complete $(n+1)$-manifold $M$ with $\Ric_M\ge0$ and positive
asymptotic volume ratio
\[
\theta = \AVR(M) :=\lim_{r\to\infty}\frac{\Vol(B_r(p))}{\omega_{n+1} r^{n+1}}>0,
\]
where $p \in M$ is an arbitrary fixed point and $\omega_{n+1}:=\Vol(B_1(0)\subset\R^{n+1})$. 

\begin{Thm}\label{Thm: main}
For every \(s>0\) there exists a bounded open set $\Omega_s\subset M$ of finite perimeter satisfying
\begin{equation}\label{Eq: per}
 \Vol(\Omega_s)=s|\Sigma|,\qquad
 \Per(\Omega_s)\le c\bigg(|\Sigma| + s^2 \int_{\Sigma} H^2\bigg),
\end{equation}
where $c > 0$ is a universal constant, $|\Sigma|$ denotes the area of $\Sigma$, and $H^2$ denotes the squared mean curvature of $\Sigma$. Moreover, the sets can be chosen nested in $s$ (i.e., $\Omega_{s_1} \subset \Omega_{s_2}$ whenever $s_1 < s_2$). 
\end{Thm}

Combined with the isoperimetric inequality for manifolds with nonnegative Ricci curvature \cite{B23}, Theorem~\ref{Thm: main} gives the following $L^2$ Willmore-type inequality.
\begin{Thm}[$L^2$ Willmore inequality]\label{Thm: Willmore}
Under the previous assumptions, there exists a constant $c_n > 0$, depending only on $n$, such that
\begin{equation}\label{Eq: Willmore}
\int_{\Sigma} H^2 \ge c_n \theta^{2/n}|\Sigma|^{(n-2)/n}.
\end{equation}
\end{Thm}

\begin{Rem}
The codimension one assumption for $\Sigma$ is sharp in Theorem~\ref{Thm: Willmore}. Indeed, the complex line bundle over $\mathbb{CP}^2$ equipped with Calabi's generalized Eguchi--Hanson metric is Ricci flat and has positive AVR, but its zero section is a compact (real) codimension two submanifold which is totally geodesic \cite{C79} (see also \cite[Theorem 3 and proof of Corollary 10]{L25}). 
\end{Rem}

As an immediate corollary, we obtain an upper bound on the maximal existence time for the smooth mean curvature flow depending on the initial area of the hypersurface. 
\begin{Cor}\label{Cor: MCT existence}
Under the previous assumptions, let $\{\Sigma_t\}_{0 \le t < T_{\textrm{max}}}$ be a maximal smooth mean curvature flow of nonempty closed embedded hypersurfaces. Setting $A(t) := |\Sigma_t|$, we have
\[
A(t)^{2/n} + \frac{2c_n}{n} \theta^{2/n}t \le A(0)^{2/n}.
\]
Consequently,
\[
T_{\textrm{max}} \le \frac{n}{2c_n} \theta^{-2/n}A(0)^{2/n}. 
\]
\end{Cor}

More generally, our methods give the following $L^2$ Michael--Simon inequality. 
\begin{Thm}[$L^2$ Michael--Simon Sobolev inequality]\label{Thm: Michael-Simon}
Under the previous assumptions with $ n \ge 3$, there exists a constant $c_n >0 $, depending only on $n$, such that every
$f\in W^{1,2}(\Sigma)$ satisfies
\begin{equation}\label{Eq: Sobolev}
 \bigg(\int_\Sigma |f|^{2n/(n-2)}\bigg)^{(n-2)/n}
 \le c_n\theta^{-2/n}\int_\Sigma
       \bigg(|\nabla_\Sigma f|^2+H^2 f^2\bigg).
\end{equation}
\end{Thm}

As an application, we obtain the following extension of Topping's estimate on the diameter in terms of the mean curvature \cite{T08}. 
\begin{Cor}\label{Cor: diam bound}
Under the previous assumptions with $ n \ge 3$, there exists a constant $c_n > 0$, depending only on $n$, such that the intrinsic diameter $\diam(\Sigma)$ of $\Sigma$ is bounded by
\[
\diam(\Sigma) \le c_n \theta^{-1} \int_{\Sigma} |H|^{n-1}.
\]
\end{Cor}

\subsection{Background}\label{Subsec: background}

In \cite{MS73}, Michael and Simon established an $L^1$ Sobolev inequality\footnote{$L^p$ in this context refers to the power on the mean curvature in the inequality.} for generalized submanifolds of Euclidean space. In the smooth setting, their result states that if $\Sigma^n \subset \R^{n+m}$, with $n\ge 2, m \ge 0$, is a smooth submanifold, possibly with boundary $\partial \Sigma$, and $f \in C^1_c(\Sigma \setminus \partial \Sigma)$, then
\[
\bigg(\int_{\Sigma} |f|^{n/(n-1)}\bigg)^{(n-1)/n} \le c_n \int_{\Sigma} \bigg(|\nabla_\Sigma f| +  |\mathbf H||f|\bigg),
\]
where $\mathbf H$ is the mean curvature vector. Sobolev inequalities for minimal graphs had been established earlier by Miranda \cite{M67} (see also \cite{BDGM69}). Independently, Allard proved a corresponding version of the Michael--Simon inequality in the varifold setting, albeit with a constant $c$ depending on both $n$ and $m$ \cite[Section 7]{A72}. Some well-known immediate consequences include an isoperimetric inequality and a mean-value estimate for nonnegative subharmonic functions on minimal submanifolds. Using the Alexandrov--Bakelman--Pucci (ABP) method, Brendle \cite{B21} later obtained a sharp version in codimensions $m\le2$ (see also \cite{BE23} for an alternate proof using optimal transport and \cite{HX26} for an extension of this sharp estimate to codimensions $m \le 4$). 

By H\"older's inequality, the $L^1$ Michael--Simon Sobolev inequality implies $L^p$ Sobolev inequalities for every $p \in [1, n)$ (see for instance \cite[Theorem 1.1]{CM22}). Recently, Case and Mengesha proved a sharp $L^2$ inequality in arbitrary codimension \cite[Theorem 1.1]{CM26}. In fact, their argument gives a general sharp inequality for all immersions into conformally developable manifolds \cite[Theorem 1.3]{CM26}. 

The extension of the Michael--Simon inequality to a manifold setting has a rich history:
\begin{enumerate}
    \item Hoffman and Spruck \cite{HS74} extended the approach of Michael--Simon to obtain the $L^1$ inequality for ambient manifolds with an upper sectional curvature bound and a lower injectivity radius bound.
    \item Brendle \cite{B23} extended the ABP method used in \cite{B21} to obtain the $L^1$ inequality for ambient manifolds with nonnegative sectional curvature and positive AVR, sharp in codimensions $m \le 2$.
    \item Wang, Ma--Wu, and Kwong--Lee--Ricci \cite{Wan24, MW24, KLR26} obtained $L^1$-inequalities, sharp in codimensions $m \le 2$, for ambient manifolds with nonnegative intermediate Ricci curvature (at some appropriate index) and positive AVR. The first paper used an optimal transport method while the latter two used the ABP method. 
\end{enumerate} 

A closely related inequality is the following sharp $L^{n}$ Willmore inequality, which Willmore \cite{W65} originally proved for two-surfaces in $\R^3$. If $\Sigma^n \subset M^{n+1}$ is a closed hypersurface and $M$ has nonnegative Ricci curvature and AVR $\theta > 0$, then
\[
\int_{\Sigma} |H|^{n} \ge n^n|S^{n}| \theta. 
\]
The above inequality is a direct consequence of an estimate of Heintze--Karcher on the volume of tubular neighborhoods of $\Sigma$ \cite[Remark 2]{HK78} (see also \cite{Wan23} and \cite[Section 6]{Bre26}). The original argument of Heintze--Karcher in fact gives an estimate for all codimensions under a nonnegative sectional curvature assumption. Agostiniani, Fogagnolo, and Mazzieri \cite{AFM20} later gave another proof of the inequality using a harmonic potential method. 

The $L^1$ Michael--Simon inequality in the Euclidean or nonnegative sectional curvature case immediately implies a nonsharp Willmore inequality, by taking $f \equiv 1$ on the surface and applying H\"older's inequality. In fact, this argument gives an inequality even for $\Sigma$ with boundary. In the case with nonnegative sectional curvature, it has the form 
\[
\int_{\Sigma} |H|^{n}  + \frac{|\partial \Sigma|}{|\Sigma|^{\frac{n-1}{n}}} \ge c_n \theta.
\]
It is unclear to the author whether it is possible to obtain such an estimate using a variant of the original argument by Heintze--Karcher. A natural approach is
to apply the Willmore inequality to a thin tubular thickening of $\Sigma$. However, the rounded region near $\partial\Sigma$ contributes a term of order $|\partial\Sigma|$ to the $L^1$ mean curvature integral, while its contribution to the $L^n$ mean curvature integral is of order
$\veps^{1-n}|\partial\Sigma|$, where $\veps$ is the thickness. This is in some sense why an $L^1$ inequality is natural if one wishes to establish an estimate for submanifolds with boundary. 

If we stop short of applying H\"older's inequality, we instead obtain an $L^1$ Willmore-type (also called Minkowski-type) inequality of the form
\[
\int_{\Sigma} |H| \ge c_n \theta^{1/n}|\Sigma|^{(n-1)/n},
\]
in the case where $\Sigma$ is without boundary. In the nonnegative Ricci curvature setting, Benatti, Fogagnolo, and Mazzieri \cite{BFM24} established a sharp variant of this estimate for hypersurfaces $\Sigma = \partial \Omega$ bounding a bounded open set $\Omega$. Their inequality replaces $|\Sigma|$ by $|\partial \Omega^*|$, where $\Omega^*$ is the strictly outward minimizing hull of $\Omega$. This weakens the estimate, as $|\partial \Omega^*|$ can be substantially smaller than $|\Sigma|$. Their proof uses monotonicity formulas along the level sets of $p$-capacity potentials. Benatti, Pluda, and Pozzetta \cite{BPP24} subsequently recovered this inequality as part of a family of $L^p$ estimates obtained from monotonicity formulas along the weak inverse mean curvature flow.  

\subsection{Overview of the proof}\label{Subsec: overview}
Many of the proofs of the Michael--Simon inequality from Subsection~\ref{Subsec: background} use auxiliary maps or evolutions to relate the area measure of the submanifold $\Sigma$ to ambient volume. These include the ABP method used by Brendle \cite{B21, B23}, the optimal transport method used by Brendle--Eichmair \cite{BE23}, and more recently, the heat flow method used by De Philippis--Gennaioli--Pigati--Rindler \cite{DPGPR26} (see also \cite{CLY84}). The same is true for the Willmore inequality \cite{HK78, AFM20, BFM24, BPP24}. Our method follows a similar principle: we use partial balayage to redistribute area measure on the hypersurface $\Sigma$ into the ambient manifold. 

Classical balayage is a potential theoretic tool for obtaining, from an initial mass distribution $\mu$ in some closed domain $\Omega \subset \R^n$, another distribution $\nu$ of the same mass on $\partial \Omega$, so that the Newtonian potentials of $\mu$ and $\nu$ coincide outside $\Omega$. The idea goes back to Green and Gauss (see \cite{D84}) and the name ``balayage", which means ``sweeping" in French, was given by Poincar\'e, since the method \textit{sweeps out} the original measure $\mu$ to the boundary. The resulting measure $\nu$ can be found by solving the Dirichlet problem
\[
\mathbf \Delta u = - \mu \; \text{in Int$(\Omega)$} \quad \quad  u = 0 \; \text{on $\partial \Omega$}
\]
and taking $\nu = \mathbf \Delta u + \mu$ in $\Omega$, where $\mathbf \Delta$ is the distributional Laplacian. 

In partial balayage, instead of sweeping the initial measure to a prescribed boundary, one sweeps any excess of $\mu$ against the Lebesgue measure $\dd V$ (i.e., $(\mu - \dd V)_+$) uniformly with density one onto an a priori unknown full dimensional set. Concretely, for compactly supported $\mu$, we solve the obstacle problem
\[
u \ge 0, \quad \mathbf\Delta u \le \dd V - \mu, \quad \mathbf\Delta u = \dd V - \mu \text{ on $\{u > 0\}$}, 
\]
among compactly supported $u$ in $\R^n$. The resulting measure is
\[\nu = \dd V \mrestr{\{u>0\}} + \mu \mrestr{\{u = 0\}}.\]
Partial balayage has been studied in the Euclidean setting \cite{S79, S82, S83, G85, G90, GS94} and in the Riemannian setting \cite{GR16}. If one solves the partial balayage problem with $\mu$ replaced by $\mu_t:= t\mu$ for every $t > 0$ (as we do in this paper), with solution $u_t$, then the increasing family of open sets $\{u_t > 0\}$ is the Hele--Shaw flow, or Laplacian growth, with injection $\mu$ \cite{G85, S83, GS94}. Roughly, the Hele--Shaw flow models the growth of a region of viscous fluid squeezed between two closely spaced parallel plates, with fluid injected at the rate prescribed by $\mu$. In this interpretation, $\{u_t > 0\}$ is the region occupied by the fluid at time $t$, and $u_t$ is the time-integrated pressure of the flow. 

In the context of the $L^2$ Willmore inequality of this paper (Theorem~\ref{Thm: Willmore}), we start with a closed hypersurface $\Sigma^n \subset M^{n+1}$ and solve the partial balayage equation for $\mu = s \dd A_\Sigma$ with $s > 0$, where $\dd A_\Sigma$ is the area measure on $\Sigma$. Since $s \dd A_\Sigma$ is singular with respect to $\dd V$, this is equivalent to solving
\[
\mathbf \Delta u = \mathbf 1_{\{u > 0\}}\, \dd V - s \dd A_\Sigma.
\]
For each $s$, we obtain the swept out set $\Omega_s$ with $\Vol(\Omega_s) = s|\Sigma|$. It is possible to then control the perimeter of $\Omega_s$ using Bochner's formula and the balayage equation. 

As a local model, consider the flat hyperplane $\Sigma = \R^{n} \times \{0\} \subset M = \R^{n+1}$. Although $\Sigma$ is not a compact hypersurface, this serves as an instructive example of our methods. The function
\[
u(y,t) = \frac{1}{2} \bigg(\frac{s}{2} - |t|\bigg)^2_+
\]
satisfies the partial balayage equation
\[
\mathbf \Delta u = \mathbf 1_{\{|t| < s/2\}} \dd V - s \dd A_\Sigma. 
\]
For a bounded domain $D \subset \R^{n}$, the volume of $\{u > 0\} \cap \{y \in D\}$  is exactly $s|D|$. 

In this case, $\partial \Omega_s =\{t = -s/2,s/2\}$ and so its area can be computed explicitly. Nevertheless, we describe a method
for recovering this area directly from $u$, since it
suggests a general argument. Consider
\[
F = \sqrt{2u} = \bigg(\frac{s}{2} - |t|\bigg)_+.
\]
Its distributional Laplacian is 
\[
\mathbf \Delta F = \dd A_{\{t = -s/2\}} + \dd A_{\{t=s/2\}} - 2 \dd A_{\Sigma}.
\]
For every bounded domain $D \subset \R^{n}$, $\mathbf \Delta F$ has total mass zero on $D \times \R$ (it is only necessary to consider $D \times \R$ in the model case since $F$ is not compactly supported; for the actual problem the functions we consider will be). Consequently, the free boundary area can be computed by the Laplacian on the original surface $\Sigma$, determined by the jump in the normal derivative of $F$ at $\Sigma$. 

For the actual problem, we construct somewhat more complicated auxiliary functions $F_\delta$ using $u$, depending on a parameter $\delta >0$ (see \eqref{Eq: Fd def} and Remark~\ref{Rem: why}). These functions $F_\delta$ serve an analogous purpose to $F$ in the model case. The distributional Laplacian of $F_\delta$ is controlled using Bochner's formula and the partial balayage equation, and the mean curvature of $\Sigma$ enters when computing the normal derivatives of $F_\delta$ at $\Sigma$. Putting everything together proves Theorem~\ref{Thm: main}.

Once Theorem~\ref{Thm: main} is proved, Theorem~\ref{Thm: Willmore} follows by applying the isoperimetric inequality of \cite{B23} for $\Omega_s$ and optimizing over $s > 0$. To prove Theorem~\ref{Thm: Michael-Simon}, we extend the partial balayage construction and the perimeter estimate to weighted area measures $\mu=\sigma\,\dd A_\Sigma$, where $\sigma$ is a smooth nonnegative function on $\Sigma$.

\subsection*{Acknowledgment}
The author thanks Alessandro Pigati for helpful conversations during the writing of this paper. This research is funded by the European Research Council (ERC) through StG 101165368 ``MAGNETIC.''
Views and opinions expressed are however those of the author only and do not necessarily reflect those of the European Union or the European Research Council.

\subsection*{Disclosure on AI usage}
This paper arose in collaboration with ChatGPT-6. ChatGPT was used for proof exploration, literature search, and editing help. The final presentation is due to the author, who takes full responsibility for the mathematical contents of this paper. 

\section{Partial balayage}\label{Sec: Bay}

For fixed $s>0$, consider the energy
\begin{equation}\label{eq:energy}
 \mathcal E_s(v)
   :=\int_M\left(\frac12\abs{\nabla v}^2+v\right)
     - \int_\Sigma sv,
\end{equation}
defined on the domain 
\[
\mathcal K := \{v \in L^1(M): \nabla v \in L^2(M)\},
\]
where $\nabla v$ is understood in the distributional sense. We note that the Poincar\'e inequality immediately implies $v \in H^1_{\mathrm{loc}}(M)$. This energy was studied by Gustafsson--Roos for compact $M$ in their treatment of partial balayage on Riemannian manifolds \cite{GR16}.  

We consider the minimization of $\mathcal E_s$ over
\[
\mathcal K_+ := \mathcal K \cap \{v \ge 0\}. 
\]
In this paper, we will denote by $\mathbf{\Delta}$ the distributional Laplacian and $\Delta$ the classical Laplacian, where the quantities are defined. We will denote by $\dd V$ and $\dd A_\Sigma$ (or simply $\dd A$ where the context is clear) the Riemannian volume measure on $M$ and the induced area measure on $\Sigma$, respectively. By an abuse of notation, these will also refer to the corresponding volume and area densities in the integral. 

\begin{Pro}[{cf.~\cite[Theorem 5.1]{GR16}}]\label{Pro: Bay}
Let $M$ be a complete, connected Riemannian manifold of infinite volume and let $\Sigma \subset M$ be a smooth compact embedded hypersurface without boundary. Let $s > 0$. Then $\mathcal E_s$ has a unique minimizer over $\mathcal K_+$. Moreover, this minimizer is the unique $u \in \mathcal K_+$ such that 
\begin{equation}\label{Eq: distribution eq}
\mathbf\Delta u = \mathbf{1}_{\{u > 0\}} \, \dd V - s \, \dd A_\Sigma
\end{equation}
in the distributional sense on $M$, i.e., for every $\varphi \in C^{\infty}_{c}(M)$,
\[
-\int_{M} \inner{\nabla u}{\nabla \varphi} = \int_{\{u > 0\}} \varphi - \int_{\Sigma} s\varphi.
\]
\end{Pro}

\begin{proof}
Let $K$ be a connected and relatively compact open domain in $M$ with smooth boundary, such that 
\[
\Sigma \subset K \; \; \text{and} \; \; \Vol(K) > 2s|\Sigma|.
\]
For $v \in \mathcal K_+$, let 
\[
v_K := \fint_{K} v
\]
be the average of $v$ on $K$. In the following $C$ denotes a constant that may change from line to line and depend on $s$, $\Sigma$ and $K$. Applying the trace and Poincar\'e inequalities, we obtain
\[
\|v - v_K\|_{L^2(\Sigma)} \le C \|v-v_K\|_{H^1(K)} \le C\|\nabla v\|_{L^2(K)}.
\]
Therefore,
\begin{align*}
    \int_{\Sigma} sv  &\le \int_{\Sigma} sv_K + \int_{\Sigma} s|v - v_K|\\
    &\le sv_K|\Sigma| + C \|\nabla v\|_{L^2(K)}\\
    &\le \frac{1}{2} \|v\|_{L^1(M)} + C\|\nabla v\|_{L^2(M)}\\
    &\le \frac{1}{2} \|v\|_{L^1(M)} + \frac{1}{4}\|\nabla v\|_{L^2(M)}^2+4C^2,
\end{align*}
where the second inequality follows from the previous estimate and Cauchy--Schwarz, and the third inequality follows from our choice of $K$. Combining this with \eqref{eq:energy}, we obtain the coercivity estimate
\[
\mathcal E_s(v)\ge 
\frac12\|v\|_{L^1(M)}+\frac14\|\nabla v\|_{L^2(M)}^2-4C^2, \quad v \in \mathcal K_+.
\]

Consider now a minimizing sequence $(u_i)_{i \in \N}$ for $\mathcal E_s$ in $\mathcal K_+$. It follows from the coercivity estimate that the sequence is uniformly bounded in $L^1(M)$, with uniformly bounded gradients in $L^2(M)$. The Poincar\'e inequality thus implies that for each connected and relatively compact $K \subset M$ with smooth boundary, the sequence is uniformly bounded in $H^1(K)$. By a standard diagonal argument along a compact exhaustion $(K_j)_{j \in \N}$ of $M$ by such domains, we find that $u_i$ subconverges weakly in $H^1_{\mathrm{loc}}(M)$ to some $u \in \mathcal K_+$. It is not difficult to check arguing along the compact exhaustion and using the weak lower semicontinuity of the Dirichlet integral that
\[
\mathcal E_{s}(u) \le \liminf_{i} \mathcal E_s(u_i).
\]
In particular, $u$ is a minimizer of $\mathcal E_s$ over $\mathcal K_+$.

To prove uniqueness, assume that $u$ and $v$ are both minimizers of $\mathcal E_s$ over $\mathcal K_+$. We have $\frac{u+v}{2} \in \mathcal K_+$ and 
\[
\mathcal E_s\bigg(\frac{u+v}{2}\bigg)
=\frac{\mathcal E_s(u)+\mathcal E_s(v)}2
-\frac18\int_M|\nabla u-\nabla v|^2.
\]
It follows from minimality that $\nabla u=\nabla v$ almost everywhere, which implies $u = v$.

Next, we prove \eqref{Eq: distribution eq}. First, observe that for any nonnegative $\varphi \in C^{\infty}_{c}(M)$, we have $u + \veps \varphi \in \mathcal K_+$ for $\veps > 0$. 
By the minimality of $u$, differentiating $\mathcal E_s$ at $\veps = 0$ gives
\[
0 \le \int_{M} \inner{\nabla u}{\nabla\varphi} + \int_{M} \varphi - \int_{\Sigma} s \varphi. 
\]
This implies $\mathbf\Delta u \le \dd V - s \dd A_\Sigma$. 

Let $\rho := \dd(\cdot, \Sigma)$ be the distance function to $\Sigma$. For $\ell > 0$, set $T_\ell := \{x \in M:\rho(x) < \ell\}$ and consider the function $b := (\ell - \rho)_+^2$ defined on $M$. By choosing $\ell$ sufficiently small, we may assume that $\rho$ is smooth on $T_\ell \setminus \Sigma$. It follows from a simple computation in normal coordinates that
\[
\mathbf\Delta b
=\mathbf1_{\{0<\rho<\ell\}}
  \big(2 - 2(\ell-\rho)\Delta\rho\big)\,\dd V
-4\ell\,\dd A_\Sigma.
\]
Moreover, $\Delta \rho \le C$ on $T_\ell \setminus \Sigma$ by the compactness of $\Sigma$. Thus, by possibly decreasing $\ell$, we may assume that
\[
\mathbf1_{\{0<\rho<\ell\}}
  \big[2-2(\ell-\rho)\Delta\rho\big]\,\dd V \ge \mathbf1_{\{0<\rho<\ell\}}\,\dd V \; \; \text{and} \; \; 4\ell \le s. 
\]
Therefore,
\[
\mathbf\Delta (b- u) \ge -\mathbf 1_{M \setminus T_\ell} \, \dd V + (s-4\ell)\, \, \dd A_{\Sigma}. 
\]
Testing the previous inequality with $\varphi = (b-u)_+ \in H^1(M)$, we obtain
\[
-\int_M \inner{\nabla (b-u)}{\nabla \varphi} \ge -\int_{M \setminus T_\ell} \varphi +  \int_{\Sigma}(s - 4\ell) \varphi . 
\]
The right side is nonnegative, since $\varphi = 0$ in $M \setminus T_\ell$ and $4\ell \le s$. On the left, we have $\nabla \varphi = \mathbf1_{\{b > u\}} \nabla(b-u)$ almost everywhere. Therefore,
\[
\int_{M} |\nabla \varphi |^2 \leq 0,
\]
and so $\varphi = 0$, and $u \ge b$ almost everywhere. In particular, $u  \ge \ell^2/4$ on $T_{\ell/2}$. Therefore, for any nonnegative $\varphi \in C^{\infty}_c(M)$ supported in $T_{\ell/2}$, we have $u + \veps \varphi \in \mathcal K_+$ for any $\veps$ where $|\veps|$ is sufficiently small. Differentiating $\mathcal E_s$ as before, the minimality of $u$ gives $\mathbf\Delta u = \dd V - s \dd A_\Sigma$ on $T_{\ell/2}$. 

It now suffices to find $\mathbf\Delta u$ away from $\Sigma$. For smooth $\varphi \ge 0$ compactly supported away from $\Sigma$, consider 
\[
u_t = u - t \min(u, \veps \varphi). 
\]
By the minimality of $u$, differentiating $\mathcal E_s(u_t)$ at $t = 0$ gives
\[
\int_M \inner{\nabla u}{\nabla \min(u, \veps \varphi)} + \int_{M} \min(u, \veps \varphi)  \le 0. 
\]
Since $\int_{\{u < \veps \varphi\}} \inner{\nabla u}{\nabla \min(u, \veps \varphi)} = \int_{\{u < \veps \varphi\}} |\nabla u|^2 \ge 0$, this implies that
\[
\int_{\{u \ge \veps \varphi\}} \inner{\nabla u}{\nabla \varphi} \le 0.
\]
Sending $\veps \to 0$ and using that $u \ge 0$, we obtain 
\[
\int_{M} \inner{\nabla u}{\nabla \varphi} \le 0.
\]
Combined with the previous global bound $\mathbf\Delta u \le \dd V - s \dd A_\Sigma$, we see that $0 \le \mathbf\Delta u \le \dd V$ on $M \setminus \Sigma$. It follows from elliptic regularity that $u \in W^{2,p}_{\mathrm{loc}}(M \setminus \Sigma)$ for every $1 \le p < \infty$. In particular, $u$ has a continuous representative on $M \setminus \Sigma$ and $\{u > 0\}$ is open. It now follows easily by taking local variations of $\mathcal E_s$ that $\Delta u = 1$ on $\{u > 0\} \setminus \Sigma$. This proves $\eqref{Eq: distribution eq}$. 

Conversely, suppose that $u\in \mathcal K_+$ satisfies \eqref{Eq: distribution eq}. For $v \in \mathcal K_+$, we compute
\begin{align*}
\mathcal E_s(v) - \mathcal E_s(u) &= \int_{M} \bigg(\frac{1}{2}\big(|\nabla v|^2-|\nabla u|^2\big) +(v - u)\bigg) - \int_{\Sigma} s(v - u) \\
&= \int_{M} \bigg(\inner{\nabla u}{\nabla (v-u)} + \frac{1}{2}|\nabla (v-u)|^2 + (v-u)\bigg)- \int_{\Sigma} s(v - u) \, \dd A\\
& = \frac{1}{2} \int_{M} |\nabla (v-u)|^2 + \int_{\{u = 0\}} v \ge 0,
\end{align*}
where the last equality follows by testing \eqref{Eq: distribution eq} against suitable approximations of $v-u$, with convergence in $L^1(M)$ and convergence of gradients in $L^2(M)$. Therefore, $u$ is a minimizer of $\mathcal E_s$. This proves the characterization of the minimizer. 
\end{proof}

In the sequel we set $\Omega := \{u > 0\}$. Note that $\Sigma \subset \Omega$ by the barrier estimate on $T_{\ell/2}$ in the proof of Proposition \ref{Pro: Bay}. 

\begin{Pro}\label{Pro: Bay compact supp}
Assume $\Ric_M \ge 0$ and $\AVR(M) > 0$. Then any $u \in \mathcal K_+$ satisfying \eqref{Eq: distribution eq} is compactly supported with $\Vol(\Omega) = s|\Sigma|$. 
\end{Pro}

\begin{proof}
Let $x \in \Omega$ with $\dd(x, \Sigma) > 1$, and set 
\[w := \frac{\dd(\cdot, x)^2}{2(n+1)}.\]
It follows from Laplacian distance comparison that $\mathbf \Delta w \le \dd V$.

Let $\Omega_x$ denote the connected component of $\Omega \cap B_1(x)$ containing $x$. Since $\Delta u = 1$ on $\Omega_x$, we see that $u - w$ is subharmonic on $\Omega_x$. The maximum principle gives
\[
\max_{\partial \Omega_x} (u - w) \ge (u-w)(x) = u(x) > 0. 
\]
On $\partial \Omega_x \cap B_1(x)$, we have $u = 0$ and hence $u - w \le 0$. Thus, the maximum occurs on $\partial \Omega_x \cap \partial B_1(x)$, where $w = 1/(2(n+1))$. It follows that 
\[
\max_{\partial B_1(x)} u > \frac{1}{2(n+1)}.
\]

Assume that $u$ is not compactly supported. The preceding comparison then gives points arbitrarily far from $\Sigma$ with $u > 1/(2(n+1))$. We can therefore choose a sequence $(x_i)_{i \in \N}$ of such points with $\dd(x_i, \Sigma) > 1$ and $\dd(x_i, x_j) > 2$ for $i \neq j$. Since $u$ is nonnegative and subharmonic on $M \setminus \Sigma$, the Li–Schoen mean-value inequality \cite[Theorem 2.1]{LS84} and Bishop–Gromov give
\[
\int_{B_1(x_i)}u\,\dd V
\ge \frac{\Vol(B_1(x_i))}{C_{n+1}}\,u(x_i)
\ge \frac{\omega_{n+1}\mathrm{AVR}(M)}{2(n+1)C_{n+1}}>0.
\]
Summing over the disjoint balls contradicts the assumption that $u \in L^1(M)$.

The claim that $\Vol(\Omega) = s|\Sigma|$ follows by testing \eqref{Eq: distribution eq} with a test function $\varphi \in C^{\infty}_c(M)$ equal to $1$ on a neighborhood of $\Omega$. 
\end{proof}

\begin{Pro}\label{Pro: Bay reg}
Any $u \in \mathcal K_+$ satisfying \eqref{Eq: distribution eq} has a locally Lipschitz representative on $M$ which is:
\begin{enumerate}
    \item smooth on $\Omega \setminus \Sigma$;
    \item $W^{2,p}_{\textrm{loc}}$ for any $1 \le p < \infty$ (and hence $C^{1,\alpha}_{\textrm{loc}}$ for any $0 < \alpha < 1$) on $M \setminus \Sigma$;
    \item $C^{2,\alpha}$ for any $0 < \alpha < 1$ on each of the two closed sides of some collar neighborhood of $\Sigma$ around each $x \in \Sigma$. 
\end{enumerate}
\end{Pro}

\begin{proof}
(1) and (2) follow directly from \eqref{Eq: distribution eq} and elliptic regularity. To prove (3), consider a normal coordinate system $(y, t): U \to V \times (-t_0, t_0) \subset \R^n \times \R$ relative to $\Sigma$ around $x \in \Sigma$. Since $\Sigma \subset \Omega$, we may assume that $U \subset \Omega$ so that $\mathbf\Delta u =  \dd V - s \dd A _{\Sigma \cap U}$ on $U$. Let $H_t(y)$ denote the mean curvature of the $t$-level set at the point corresponding to $(y,t)$. Set
\[
P(y,t) = -\frac{s}{2}|t| + \frac{s}{4} H_0(y) t|t|.
\]
In coordinates, we see that
\[
\mathbf\Delta P=-s\,\dd A_\Sigma+
\bigg(\frac{s}{2}(H_0-H_t)\operatorname{sgn}(t)
+\frac{s}{2}H_tH_0|t|
+\frac{s}{4}t|t|\Delta_{g_t}H_0 \bigg)\dd V,
\]
where $g_t$ is the induced Riemannian metric on the $t$-level set. Thus $\Delta (u-P) = 1-R$ is Lipschitz on $U$, where $R$ denotes the bracketed term in the previous expression. Therefore, $u - P$ is $C^{2,\alpha}_{\textrm{loc}}$ on $U$ for every $0 < \alpha < 1$ by elliptic regularity. Since $P$ is smooth on $\{t \ge 0\}$ and $\{t \le 0\}$, claim (3) follows. Notice that we have also shown at this point that $u$ has a locally Lipschitz representative. 
\end{proof}

\begin{Pro}\label{Pro: Bay mono}
Let $t \ge s > 0$ and let $u_s, u_t \in \mathcal K_+$ be the unique minimizers of $\mathcal E_s, \mathcal E_t$ respectively. Then $u_s \le u_t$. 
\end{Pro}

\begin{proof}
Set 
\[
v := \min(u_s, u_t) \; \; \text{and} \; \; w := \max(u_s,u_t). 
\]
It follows by the locality of the Sobolev gradient that 
\[
\mathcal E_s(v) - \mathcal E_s(u_s) + \mathcal E_t(w) -  \mathcal E_t(u_t) = -(t-s) \int_{\Sigma} (u_s - u_t)_+ \; \dd A \le 0.
\]
By minimality, we must have
\[
\mathcal E_s(v) - \mathcal E_s(u_s) = \mathcal E_t(w) -  \mathcal E_t(u_t) = 0.
\]
It follows that $v = u_s$ and $w = u_t$ almost everywhere by the uniqueness of the minimizers. This proves the claim. 
\end{proof}

\section{Perimeter of the free boundary and the \texorpdfstring{$L^2$}{L2} Willmore inequality}\label{Sec: Willmore}

For this section, assume that $\Ric_M \ge 0$ and $\AVR(M)>0$. Fix $s > 0$ and the unique solution $u$ of \eqref{Eq: distribution eq}. We first build a family of auxiliary functions using $u$. These will be used for our estimate on the perimeter of $\Omega = \{u > 0\}$ later.

Define $g,h: (0,\infty) \to \R$ by 
\[
g(v)=
\begin{cases}
v^{-1/2}, & 0<v\le s^2,\\[4pt]
\dfrac{2s}{v+s^2}, & v>s^2,
\end{cases}
\qquad
h(v)=
\begin{cases}
2\sqrt v, & 0<v\le s^2,\\[4pt]
2s+\displaystyle\int_{s^2}^{v}
\left(\dfrac{2}{s}-g(z)\right)\,\dd z, & v>s^2.
\end{cases}
\]
For $\delta > 0$, set $v := u +\delta$. We define the nonnegative auxiliary function $F_\delta:M \setminus \Sigma \to \R$ by
\begin{equation}\label{Eq: Fd def}
F_\delta := g(v)|\nabla u|^2 + h(v) - h(\delta). 
\end{equation}
It follows from Proposition~\ref{Pro: Bay reg}~(3) that, at any $x \in \Sigma$, $F_\delta$ admits $C^{1,\alpha}$ extensions up to $\Sigma$ from both sides of some collar neighborhood of $\Sigma$ around $x$. 

\begin{Rem}\label{Rem: why}
We will use $\mathbf \Delta F_\delta$ to bound the perimeter of $\Omega$. We give here some motivation for our choice of $F_\delta$. Unfortunately, we do not have a purely geometric explanation for the entire formula, and part of the choice is informed by the computations of this section. 

First, as discussed in Subsection~\ref{Subsec: overview}, in the flat case $\Sigma = \R^n \times \{0\} \subset \R^{n+1}$, the solution takes the form $u = t_+^2/2$ near $\partial \Omega$, where $t$ is the signed distance to $\partial \Omega$. The identity
\[\partial_t^4 (t_+^3) = 6\dd A_{\{t=0\}}\]
then suggests looking at $\Delta^2 (u^{3/2})$ to detect the area of $\partial \Omega$. In $\Omega \setminus \Sigma$, where $\Delta u = 1$, we have
\[
\Delta (u^{3/2}) = \frac{3}{4} \bigg(\frac{|\nabla u|^2}{\sqrt{u}} + 2\sqrt{u}\bigg).
\]
The bracketed expression is exactly $F_\delta$ with $\delta$ formally set to $0$ near the free boundary, where $v = u \le s^2$.

Second, the choice of $F_\delta$ for $v > s^2$ is motivated by the boundary integral at $\Sigma$ that arises when we compute $\mathbf \Delta F_\delta(M \setminus \Sigma)$ through integration by parts. This is exactly the integral over $\Sigma$ of the jump in the normal derivative of $F_\delta$. Near $\Sigma$, it is possible that $v > s^2$. In this case, the formulas are arranged to cancel nicely to give a uniform (i.e., independent of $v$) bound for the curvature term occurring in this integral in terms of $s^2H^2$ (see \eqref{Eq: H2 comp}). 

Finally, $g$ and $h$ are chosen so that $F_\delta$ is subharmonic on $M \setminus \Sigma$ (see Lemma~\ref{Lem: Fd subharm}). This is what will allow us to bound the mass of $\mathbf \Delta F_\delta$ at (or near, as is actually the case in the proof) the free boundary $\partial \Omega$ (and thus the perimeter of $\Omega$, as discussed in the first point) in terms of $\mathbf \Delta F_\delta(M \setminus \Sigma)$. 
\end{Rem}

\begin{Lem}\label{Lem: Fd subharm}
$F_\delta$ is subharmonic on $M \setminus \Sigma$.
\end{Lem}

\begin{proof}

By Proposition~\ref{Pro: Bay reg}~(1), $u$ is smooth on $\Omega \setminus \Sigma$. Since $g, h \in C^{1,1}_{\mathrm{loc}}((0,\infty))$, Bochner's formula and the chain rule give
\begin{align}\label{Eq: Fd Bochner}
\begin{split}
 \Delta F_\delta
 &= 2g\bigg|\Hess(u)+\frac{g'}{g}\nabla u\otimes\nabla u\bigg|^2
    +2g\Ric(\nabla u,\nabla u) \\
 &\quad+\bigg(g''-\frac{2(g')^2}{g}\bigg)|\nabla u|^4
    +(g'+h'')|\nabla u|^2+h'
\end{split}
\end{align}
almost everywhere on $\Omega \setminus \Sigma$, where $g$, $h$, and their derivatives are evaluated at $v$. It follows from a direct computation that the second line of \eqref{Eq: Fd Bochner} is equal to $v^{-1/2}(|\nabla u|^2/2v -1)^2 \ge 0$ if $v < s^2$ and $h' \ge 0$ if $v > s^2$. Therefore, $\Delta F_\delta \ge 0$ on $\Omega \setminus \Sigma.$

By Proposition~\ref{Pro: Bay reg}~(2), we see that $F_\delta$ is continuous on $M \setminus \Sigma$, with $F_\delta = 0$ on $M \setminus \Omega$. In particular, it holds that for any $\veps > 0$, there exists a neighborhood $U$ of $M \setminus \Omega$ such that $F_\delta < \veps$. Combined with the fact that $F_\delta$ is subharmonic on $\Omega \setminus \Sigma$, it follows immediately that  $(F_\delta - \veps)_+$ is subharmonic on $M \setminus \Sigma$ for any $\veps > 0$. Since $F_\delta \ge 0$, the functions $(F_\delta-\veps)_+$ converge uniformly to $F_\delta$ on $M \setminus \Sigma$ as $\veps \to 0$. Passing to the limit, we see that $F_\delta$ is subharmonic on $M \setminus \Sigma$. 
\end{proof}

Next, we bound $\mathbf\Delta F_\delta(M \setminus \Sigma)$ from above. Fix $x \in \Sigma$. As in the proof of Proposition~\ref{Pro: Bay reg}~(3), we may choose a normal coordinate system $(y,t): U \to V \times (-t_0, t_0) \subset \R^{n} \times \R$ for $\Sigma$ around $x$, with $U \subset \Omega$. Let $\nu = \nabla t$ denote the normal unit vector on $\Sigma$ (in the positive $t$ direction). Since $u$ is $C^{2,\alpha}$ on $\{t \ge 0\}$ and $\{t \le 0\}$, the derivatives\footnote{For any function $f$ defined on $U$, we denote by $f_\nu^-$ and $f_\nu^+$ the limits of $\partial_t f(y,t)$ as $t \uparrow 0$ and $t \downarrow 0$ respectively, where these quantities are defined. We define $f^\pm_{\nu \nu}$, $(\nabla f)^{\pm}$, and $(\Hess f)^{\pm}$ in an analogous manner. Note that by Proposition~\ref{Pro: Bay reg}~(3), these quantities are all well-defined for $f = u$.}
\[
u_\nu^- := \lim_{t \uparrow 0} \partial_t u(y,t), \; \; u_\nu^+ := \lim_{t \downarrow 0} \partial_t u(y,t)
\]
are $C^{1,\alpha}$ on $U \cap \Sigma$. Moreover, since $u$ satisfies \eqref{Eq: distribution eq}, it is not difficult to check from a local computation that $u_\nu^- - u_\nu^+  = s$.

Let $w = \nabla_\Sigma u$. It follows directly from the definition of $F_\delta$ and Proposition~\ref{Pro: Bay reg}~(3) that
\begin{align}\label{Eq: Fd pt diff jump}
\begin{split}
(F_\delta)_\nu^\pm
&=(g'|(\nabla u)^\pm|^2+h') u_\nu^\pm
  +2g (\Hess u)^\pm(\nu,(\nabla u)^\pm)\\
&=(g'|(\nabla u)^\pm|^2+h')u_\nu^\pm
  +2g u_\nu^\pm \,u^\pm_{\nu\nu}+2g (\Hess u)^\pm(\nu,w),
\end{split}
\end{align}
where $g, h$, and their derivatives are evaluated at $v$. We have 
\begin{equation*}
 u^{\pm}_{\nu\nu}=1-\Delta_\Sigma u-Hu_\nu^\pm,\qquad
 (\Hess u)^\pm(\nu,w)=\inner{\nabla_\Sigma u^\pm_\nu}{w}-\mathrm{II}(w,w),
\end{equation*}
where $H$ is the mean curvature and $\mathrm {II}$ is the second fundamental form. Since $\Sigma$ is closed and $u_\nu^- - u_\nu^+ = s$ on $\Sigma$, the first identity gives
\begin{align}\label{Eq: Fd diff jump 1}
\begin{split}
&\int_{\Sigma} 2g u^-_\nu u^-_{\nu\nu} - 2g u^+_\nu u^+_{\nu\nu}\\ = &\int_{\Sigma} 2g(u^-_\nu - u^+_\nu)(1 - \Delta_\Sigma u) - \int_{\Sigma} 2gH((u_\nu^-)^2-(u_\nu^+)^2)\\
=& \int_\Sigma 2gs  + \int_\Sigma 2g's|\nabla_\Sigma u|^2 - \int_{\Sigma} 2gsH(u_\nu^- + u_\nu^+),
\end{split}
\end{align}
and the second identity gives 
\begin{equation}\label{Eq: Fd diff jump 2}
(\Hess u)^-(\nu,w) - (\Hess u)^+(\nu,  w) =\inner{\nabla_\Sigma u^-_\nu}{w} - \inner{\nabla_\Sigma u^+_\nu}{w} =0.
\end{equation}
We note that although the normal is chosen locally in the positive $t$-direction, \eqref{Eq: Fd diff jump 1} can be seen to consist of quantities (e.g. $H(u_\nu^-+u_\nu^+)$) that are invariant under a reversal of the normal. Therefore, \eqref{Eq: Fd diff jump 1} holds even for one-sided surfaces. The same is true for \eqref{Eq: Fd diff jump} below. 

Putting \eqref{Eq: Fd pt diff jump}-\eqref{Eq: Fd diff jump 2} together, we obtain
\begin{align}\label{Eq: Fd diff jump}
\begin{split}
 \int_\Sigma((F_\delta)_\nu^- - (F_\delta)_\nu^+)
  =s\int_\Sigma 2g+h' &-2gH(u_\nu^-+u_\nu^+)\\
     &+g'((u_\nu^-)^2+u_\nu^-u_\nu^++(u_\nu^+)^2+3|w|^2).
\end{split}
\end{align}

\begin{Lem}\label{Lem: Lap Fd bound}
$\mathbf\Delta F_\delta(M \setminus \Sigma) \le 4\sqrt{2}|\Sigma| + \frac{8}{3}s^2 \int_{\Sigma} H^2.$
\end{Lem}

\begin{proof}
Let $\rho := \dd(\cdot, \Sigma)$. Choose $\psi \in C^{\infty}_c(M)$, with $0 \le \psi \le 1$, equal to $1$ on a neighborhood of $\overline \Omega$. Choose a smooth nondecreasing function $\eta : [0, \infty) \to [0,1]$ satisfying
\[
\eta = 0 \; \; \text{on $[0,1]$}, \quad \eta = 1 \; \; \text{on $[2,\infty)$}.
\]
For sufficiently small $\veps > 0$, the function
\[
\chi_\veps = \psi \eta(\rho/\veps)
\]
belongs to $C^\infty_c(M \setminus \Sigma)$. Since $F_\delta = 0$ outside of $\overline \Omega$, the measure $\mathbf\Delta F_\delta$ is supported in $\overline \Omega$. The monotone convergence theorem therefore gives
\[
\mathbf\Delta F_\delta(M \setminus \Sigma) = \lim_{\veps \downarrow 0} \int \chi_\veps \, \dd \mathbf\Delta F_\delta. 
\]
By Proposition~\ref{Pro: Bay reg}~(2) and the definition of $F_\delta$, we have $F_\delta \in H^1_{\textrm{loc}}(M \setminus \Sigma)$. Therefore, 
\begin{align*}
\int \chi_\veps \, \dd \mathbf \Delta F_\delta &= - \int_{M \setminus \Sigma} \inner{\nabla F_\delta}{\nabla \chi_\veps}\\
&= -\frac{1}{\veps} \int_{\{\veps < \rho < 2\veps\}} \eta'(\rho/\veps) \inner{\nabla F_\delta}{\nabla \rho}\\
&= -\int_1^2 \eta'(\tau) \bigg(\int_{\{\rho=\veps \tau\}} \inner{\nabla F_\delta}{\nabla \rho} \bigg) \, \dd \tau.
\end{align*}
Since $\int_1^2 \eta'(\tau) \, \dd \tau= 1$ and the established one-sided regularity of $F_\delta$ gives 
\[\int_{\{\rho=\veps \tau\}} \inner{\nabla F_\delta}{\nabla \rho} \to \int_{\Sigma} (F_\delta)^+_\nu - (F_\delta)^-_\nu \quad \text{as $\veps \to 0$,}\]
we obtain exactly 
\[
\mathbf\Delta F_\delta(M \setminus \Sigma) = \int_\Sigma((F_\delta)_\nu^- - (F_\delta)_\nu^+). 
\]
We bound this expression using \eqref{Eq: Fd diff jump}. We have
\begin{align}\label{Eq: H2 comp}
\begin{split}
&-2gH(u_\nu^-+u_\nu^+)+g'((u_\nu^-)^2+u_\nu^-u_\nu^++(u_\nu^+)^2+3|w|^2)-\frac14s^2g'\\
=\,&-2gH(u_\nu^-+u_\nu^+)+g'\bigg(\frac{3}{4}(u_\nu^-+u_\nu^+)^2 + \frac{1}{4}s^2+3|w|^2\bigg)-\frac14s^2g'\\
\le\, &-2gH(u_\nu^-+u_\nu^+)+\frac{3}{4}g'(u_\nu^-+u_\nu^+)^2
\le \frac{4}{3} \frac{g^2}{-g'} H^2 \le \frac{8}{3}sH^2,
\end{split}
\end{align}
where the first inequality follows from $g' < 0$, the second from Young's inequality, and the third from $g^2/(-g') \le 2s$. It also follows from a direct computation that
\[
s(2g + h' + \frac{1}{4}s^2g') \le 4\sqrt{2}.
\]
Putting everything together, we obtain
\[
\mathbf\Delta F_\delta(M \setminus \Sigma) \le \int_{\Sigma} 4\sqrt{2}+\frac{8}{3}s^2H^2. \qedhere
\]
\end{proof}

\begin{proof}[Proof of Theorem~\ref{Thm: main}]
Let $\Omega_s := \{u_s > 0\}$ where $u_s$ is the unique solution to \eqref{Eq: distribution eq}. Since we have already established Propositions~\ref{Pro: Bay compact supp} and~\ref{Pro: Bay mono}, it remains to show the perimeter upper bound in Theorem~\ref{Thm: main}~\eqref{Eq: per}. For notational simplicity we will suppress the dependence on $s$ of the various objects in the rest of the proof. Set 
\[
\zeta_\delta=\min\bigg(1,\frac{(u-\delta)_+}{\delta}\bigg).
\]
Then $\zeta_\delta$ converges to $\mathbf1_\Omega$ monotonically pointwise, and therefore in $L^1$ by Proposition~\ref{Pro: Bay compact supp}. The lower semicontinuity of total variation thus yields
\[
\textrm{Per}(\Omega) \le \liminf_{\delta \downarrow 0} \int_{M} |\nabla \zeta_\delta|. 
\]
Therefore, it suffices to bound the right-hand side from above to obtain an upper bound on the perimeter of $\Omega$. We have
\[
\int_{M} |\nabla \zeta_\delta| = \int_{\{\delta < u < 2\delta\}} \frac{|\nabla u|}{\delta}.
\]
Since $\Sigma \subset \Omega =  \{u > 0\}$, we have $\{\delta < u < 2\delta\} \subset \Omega \setminus \Sigma$ for $\delta$ sufficiently small. In particular, \eqref{Eq: Fd Bochner} holds in this region for both $F_\delta$ and $F_{2\delta}$. We have
\[
\Delta F_\delta \ge \bigg(g''-\frac{2(g')^2}{g}\bigg)|\nabla u|^4
    +(g'+h'')|\nabla u|^2+h'.
\]
If we further assume $4\delta < s^2$ (so that the piecewise functions $g$ and $h$ take on their respective forms when $v \le s^2$), we obtain
\[
\Delta F_\delta \ge \frac{1}{\sqrt{u+\delta}}\bigg(\frac{|\nabla u|^2}{2(u+\delta)} - 1\bigg)^2.
\]
Similarly, we have
\[
\Delta F_{2\delta} \ge \frac{1}{\sqrt{u+2\delta}}\bigg(\frac{|\nabla u|^2}{2(u+2\delta)} - 1\bigg)^2.
\]
While both expressions can become zero on the region $\{\delta < u < 2\delta\}$, they cannot do so simultaneously. Indeed, 
\begin{align}\label{Eq: quant from zero}
\begin{split}
&\frac{1}{\sqrt{u+\delta}}\bigg(\frac{|\nabla u|^2}{2(u+\delta)} - 1\bigg)^2+\frac{1}{\sqrt{u+2\delta}}\bigg(\frac{|\nabla u|^2}{2(u+2\delta)} - 1\bigg)^2\\
= & \frac{(|\nabla u|^2 - 2(u+\delta))^2}{4(u+\delta)^{5/2}}+\frac{(|\nabla u|^2 - 2(u+2\delta))^2}{4(u+2\delta)^{5/2}}\\
\ge & \frac{(|\nabla u|^2 - 2(u+\delta))^2 +(|\nabla u|^2 - 2(u+2\delta))^2 }{128 \delta^{5/2}}\\= & \frac{(|\nabla u|^2-2u-3\delta)^2 + \delta^2}{64 \delta^{5/2}}.
\end{split}
\end{align}
If $|\nabla u|^2 \le 16 \delta$, this is at least 
\[
\frac{1}{64 \sqrt{\delta}} \ge \frac{|\nabla u|}{256 \delta}.
\]
On the other hand, if $|\nabla u|^2 \ge 16 \delta$, then, from the fact that $u < 2\delta$, we have
\[
(|\nabla u|^2 - 2(u+\delta))^2, (|\nabla u|^2 - 2(u+2\delta))^2 \ge \frac{1}{4} |\nabla u|^4.
\]
Therefore, bounding the expression in \eqref{Eq: quant from zero} from the second last line, we obtain
\[
\frac{|\nabla u|^4}{256 \delta^{5/2}} \ge \frac{|\nabla u|}{256 \delta}. 
\]
In all, we have shown that
\begin{equation}\label{Eq: lap FdF2d bound}
c(\Delta F_{\delta} + \Delta F_{2\delta}) \ge \frac{|\nabla u|}{\delta} \quad \text{ on $\{\delta < u < 2\delta\}$}.
\end{equation}
By Lemmas~\ref{Lem: Fd subharm} and~\ref{Lem: Lap Fd bound}, this implies
\begin{align*}
\int_{\{\delta < u < 2\delta\}} \frac{|\nabla u|}{\delta} &\le c \int_{\{\delta < u < 2\delta\}} \Delta F_\delta + \Delta F_{2\delta}\\ &\le c(\mathbf\Delta F_{\delta}(M \setminus \Sigma) + \mathbf\Delta F_{2\delta}(M \setminus \Sigma))\\ &\le c(|\Sigma| + s^2\int_{\Sigma} H^2). 
\end{align*}
In view of the discussion at the beginning of the proof, we have established the perimeter upper bound in Theorem~\ref{Thm: main}~\eqref{Eq: per}. 
\end{proof}

Theorem~\ref{Thm: Willmore} follows as a straightforward corollary of Theorem~\ref{Thm: main}.
\begin{proof}[Proof of Theorem~\ref{Thm: Willmore}]
Let $\Omega_s$ be as in Theorem~\ref{Thm: main}. By the sharp ambient isoperimetric inequality under nonnegative Ricci curvature \cite{B23}, Theorem~\ref{Thm: main}, and Proposition~\ref{Pro: Bay compact supp}, we have
\begin{align*}
c_1|\Sigma| + c_2s^2\int_\Sigma H^2
&\ge \textrm{Per}(\Omega_s)\\
&\ge (n+1)( \omega_{n+1}\theta)^{1/(n+1)}\text{Vol}(\Omega_s)^{\frac{n}{n+1}}\\
&=(n+1)( \omega_{n+1}\theta)^{1/(n+1)}(s|\Sigma|)^{\frac{n}{n+1}}.
\end{align*}
Since the expression on the last line is unbounded as $s \to \infty$, we see that $\int_{\Sigma} H^2 > 0$. Setting
\[
s = \Bigg(\frac{|\Sigma|}{\int_{\Sigma} H^2}\Bigg)^{1/2}
\]
and rearranging, we obtain exactly Theorem~\ref{Thm: Willmore}~\eqref{Eq: Willmore}.
\end{proof}

\section{The \texorpdfstring{$L^2$}{L2} Michael--Simon inequality}\label{Sec: Michael-Simon}

In this section, we prove Theorem~\ref{Thm: Michael-Simon}. We will follow the argument of Section~\ref{Sec: Willmore} and study the solution of \eqref{Eq: distribution eq} replacing $s \dd A_\Sigma$ with $\sigma \dd A_\Sigma$, where $\sigma$ is a nonnegative smooth density on $\Sigma$. There are two main points to address. First, $\sigma$ may vanish, so the comparison used in the proof of Proposition~\ref{Pro: Bay} no longer guarantees that all of $\Sigma$ lies in $\Omega = \{u>0\}$. Second, the difference of the one-sided normal derivatives of $u$ on $\Sigma$ (i.e., $u_\nu^- - u_\nu^+$) is now $\sigma$ instead of $s$, so the tangential derivative of $\sigma$ contributes an additional term in the  calculation of $\Delta F_\delta(M\setminus\Sigma)$. We note that the results of Sections~\ref{Sec: Bay} and \ref{Sec: Willmore} are largely special cases of those of the present section. Nevertheless, since the arguments of those sections provide the essential heuristics but are somewhat less technically involved, we present them separately for the sake of clarity. 

For $\sigma\in C^\infty(\Sigma)$ with $\sigma\ge0$, consider the energy
\begin{equation}\label{Eq: weighted positive energy}
\widehat{\mathcal E}_\sigma(v)
:=\int_M\bigg(\frac12|\nabla v|^2+v_+\bigg)
-\int_\Sigma\sigma v,
\qquad v\in\mathcal K,
\end{equation}
where $v_+:=\max (v,0)$ and $\mathcal K$ is the class defined in Section~\ref{Sec: Bay}. On $\mathcal K_+$, this functional agrees with the energy defined in \eqref{eq:energy} with $s$ replaced by $\sigma$. It is easy to see that $\widehat{\mathcal E}_\sigma(v) > \widehat{\mathcal E}_\sigma(v_+)$ whenever $v_- := \max(-v, 0) \not\equiv 0$. Therefore, any minimizer of $\widehat{\mathcal E}_\sigma$ is nonnegative and also solves the minimization problem in $\mathcal K_+$. In fact, as we will see in this section, it is possible to recover all the results in Section~\ref{Sec: Bay} by minimizing $\widehat{\mathcal E}_s$ over $\mathcal K$ (instead of $\mathcal E_s$ over $\mathcal K_+$), with minor changes in the arguments. 

We first establish the PDE characterization and the regularity properties of the minimizer (cf. Propositions~\ref{Pro: Bay}-\ref{Pro: Bay reg}). We assume that $\Ric_M \ge 0$ and $\AVR(M)>0$ for the rest of the section. 
\begin{Pro}\label{Pro: weighted Bay}
The energy $\widehat{\mathcal E}_\sigma$ has a unique minimizer $u\in\mathcal K$. This minimizer is nonnegative, has a locally Lipschitz representative, is compactly supported, and satisfies
\begin{equation}\label{Eq: weighted distribution eq}
\mathbf\Delta u=\mathbf1_\Omega\,\dd V-\sigma\,\dd A_\Sigma,
\qquad \Omega:=\{u>0\},
\end{equation}
in the distributional sense on $M$. Moreover,
\[
\Vol(\Omega)=\int_\Sigma\sigma.
\]
The function $u$ is smooth on $\Omega\setminus\Sigma$ and belongs to $W^{2,p}_{\mathrm{loc}}(M\setminus\Sigma)$ for every $1\le p<\infty$.

In a normal coordinate system $(y,t)$ relative to $\Sigma$, the function
\begin{equation}\label{Eq: weighted remainder}
r(y,t):=u(y,t)+\frac{\sigma(y)}2|t|
\end{equation}
belongs to $W^{2,p}_{\mathrm{loc}}$ for every $1\le p<\infty$. In particular, $\nabla u$ is classically defined on $M\setminus\Sigma$ and extends continuously to $\Sigma$ from each local side. The tangential components of the two extensions agree.
\end{Pro}

\begin{proof}
If $\sigma\equiv0$, the claims hold with $u=0$. We therefore assume that $\sigma$ is not identically zero. We first establish existence of the minimizer. 

For $v\in\mathcal K_+$, the coercivity estimate 
\[
\widehat{\mathcal E}_\sigma(v)
\ge\frac14\|\nabla v\|_{L^2(M)}^2
+\frac12\|v\|_{L^1(M)}-C,
\]
where $C$ is a constant depending on $\Sigma$, $\sigma$, and the chosen domain $K$, follows as in the proof of Proposition~\ref{Pro: Bay} (the only necessary change is to have $K$ such that $\Vol(K) > 2 \int_\Sigma \sigma$). The existence of a unique minimizer $u$ of $\widehat{\mathcal E}_\sigma$ in $\mathcal K_+$, and hence also a unique minimizer in $\mathcal K$, then follows by the same argument as in that proof as well. 

We next show that $u$ satisfies \eqref{Eq: weighted distribution eq}. For $\varphi\in C_c^\infty(M)$ with $\varphi\ge0$, set
\[
L(\varphi):=\int_M\inner{\nabla u}{\nabla\varphi}
-\int_\Sigma\sigma\varphi.
\]
Since $u, \varphi \ge 0$, the minimality of $\widehat{\mathcal E}_{\sigma}(u)$ gives
\[
0\le\lim_{t\downarrow0}
\frac{\widehat{\mathcal E}_\sigma(u+t\varphi)
-\widehat{\mathcal E}_\sigma(u)}{t}
 = L(\varphi)+\int_M\varphi.
\]
For the perturbation $u-t\varphi$, observe that
\[
-\varphi \le \frac{(u-t\varphi)_+-u}{t} \le 0, \qquad 
\frac{(u-t\varphi)_+-u}{t} \longrightarrow -\mathbf1_{\Omega}\varphi \quad \text{almost everywhere}.
\]
Dominated convergence and minimality therefore give
\[
0 \le \lim_{t\downarrow0} \frac{\widehat{\mathcal E}_\sigma(u-t\varphi)-\widehat{\mathcal E}_\sigma(u)}{t} = -L(\varphi) - \int_{\{u>0\}}\varphi.
\]
Combining the two inequalities, we obtain
\begin{equation}\label{Eq: weighted variational bounds}
\mathbf1_{\Omega} \dd V \le \mathbf\Delta u +\sigma\,\dd A_\Sigma \le \dd V,
\end{equation}
in the distributional sense. In particular, the middle distribution is a nonnegative measure dominated by the volume measure $\dd V$. Consequently, there is a function $q \in L^\infty(M)$ such that
\begin{equation}\label{Eq: weighted bounded density}
\mathbf\Delta u = q\,\dd V - \sigma\,\dd A_\Sigma, \qquad \mathbf1_{\Omega} \le q \le 1
\quad \text{almost everywhere}.
\end{equation}

Before showing that $q = \mathbf1_{\Omega}$, we first establish the regularity of $u$. In normal coordinates $(y,t)$ relative to $\Sigma$, set
\[
P(y,t) := -\frac{\sigma(y)}{2}|t|.
\]
If $g_t$ is the induced metric and $H_t$ is the mean curvature of the $t$-level set, a direct computation gives
\[
\mathbf\Delta P = R\,\dd V - \sigma\,\dd A_\Sigma, \qquad \text{where }R = -\frac{\sigma}{2}H_t\operatorname{sgn}(t) - \frac{|t|}{2}\Delta_{g_t}\sigma.
\]
The function $R$ is locally bounded, and \eqref{Eq: weighted bounded density} gives
\[
\mathbf\Delta(u-P) = (q-R) \dd V
\]
on the coordinate neighborhood. Elliptic regularity thus implies that $u-P \in W^{2,p}_{\mathrm{loc}}$ for every $1 \le p < \infty$ in this neighborhood. Away from $\Sigma$, the same regularity applies directly to $u$, since $\mathbf\Delta u = q \dd V$ there. Taking $p$ arbitrarily large shows that $u-P$ is locally $C^{1,\alpha}$ for every $0<\alpha<1$. Hence $u$ has a locally Lipschitz representative and its gradient extends continuously to $\Sigma$ from each local side as claimed. The tangent components of the extensions from both sides agree, since $P$ vanishes on $\Sigma$ and its tangential derivatives tend to zero from both sides.

By \eqref{Eq: weighted bounded density}, $q=1$ almost everywhere on $\Omega$. On $M \setminus \Omega$, the $W^{2,p}_{\mathrm{loc}}$ regularity of $u$ and Sobolev locality give
\[
\nabla u=0,\qquad \Hess u=0
\]
almost everywhere. Hence $q = 0$ almost everywhere on $M \setminus \Omega$. Putting everything together, we have proven \eqref{Eq: weighted distribution eq}. Since $\Delta u = 1$ on $\Omega \setminus \Sigma$, elliptic regularity implies that $u$ is smooth on $\Omega \setminus \Sigma$. 

The claim that $u$ is compactly supported with $\Vol(\Omega) = \int_{\Sigma} \sigma$ follows exactly as in the proof of Proposition~\ref{Pro: Bay compact supp}. 
\end{proof}

Fix $\sigma$ and write $u = u_\sigma$ and $\Omega = \{u>0\}$. Let $s, \delta >0$ be constants to be fixed later and let $g, h, F_\delta$ be the functions defined in Section~\ref{Sec: Willmore}. We recall that all three functions are nonnegative by definition. The subsequent lemma follows by the proof of Lemma~\ref{Lem: Fd subharm}. 

\begin{Lem}\label{Lem: weighted Fd subharm}
The function $F_\delta$ is subharmonic on $M\setminus\Sigma$.
\end{Lem}

Set
\[
\Sigma_+ = \{x \in \Sigma : \sigma(x) > 0\},
\qquad
E := \int_{\Sigma_+} \bigg(\sigma H^2 + \frac{|\nabla_\Sigma\sigma|^2}{\sigma} \bigg).
\]
Since $\sigma$ is nonnegative, we have $|\nabla_\Sigma \sigma| = 0$ whenever $\sigma = 0$.  The assumptions that $\sigma$ is smooth and $\Sigma$ is compact thus imply that $|\nabla_\Sigma \sigma|^2/{\sigma}$ is bounded from above on $\Sigma_+$. In particular, $E < \infty$. 

\begin{Lem}\label{Lem: weighted Lap Fd bound}
$\mathbf\Delta F_\delta(M\setminus\Sigma) \le 4\sqrt2|\Sigma_+| + \frac{8}{3}sE+\frac{3}{s} \int_{\Sigma} \sigma.$
\end{Lem}

\begin{proof}
Since we have not established the $C^{2,\alpha}_{\textrm{loc}}$ regularity of $u$ on the two sides of a collar neighborhood of $\Sigma$ as in Proposition~\ref{Pro: Bay reg}~(3), the pointwise computation \eqref{Eq: Fd pt diff jump}, and thus also \eqref{Eq: Fd diff jump}, is no longer justified. Nevertheless, we can give a suitable replacement. 

Assume that $\Sigma$ is two-sided and choose a signed normal coordinate system $(y,t)$ ($t \in (-t_0, t_0)$) with $\nu=\nabla t$; in the case where $\Sigma$ is one-sided, it is not difficult to see that we can perform the following calculations on the normal double cover and divide the surface integral by two to obtain the same result. Set 
\[
w := \nabla_{\Sigma} u, \quad u_\nu^- := \lim_{t \uparrow 0} \partial_t u(y,t), \quad u_\nu^+ := \lim_{t \downarrow 0} \partial_tu(y,t)
\]
as in Section~\ref{Sec: Willmore} (note that $u$ is locally $C^{1,\alpha}$ on both sides of $\Sigma$ by Proposition~\ref{Pro: weighted Bay} and Sobolev embedding). The decomposition in \eqref{Eq: weighted remainder} gives
\[
u_\nu^- = r_\nu|_\Sigma + \frac{\sigma}{2}, \quad u_\nu^+ = r_\nu|_\Sigma - \frac{\sigma}{2}, \quad u_\nu^- - u_\nu^+ = \sigma. 
\]

Let $\Sigma_t$ denote the $t$-level set and let $H_t$ and $\mathrm{II}_t$ denote its mean curvature and second fundamental form with respect to $\nu$. Since $u$ is in $W^{2,p}_{\mathrm{loc}}$ on $M \setminus \Sigma$, it is not difficult to check that $u|_{\Sigma_t} \in W^{2,p}(\Sigma_t)$ and $u_\nu |_{\Sigma_t} \in W^{1,p}(\Sigma_t)$ for almost every $t \in (-t_0, t_0) \setminus \{0\}$, and
\[
u_{\nu \nu}=\mathbf1_\Omega-\Delta_{\Sigma_t}u-H_t u_\nu,
\quad
\Hess u (\nu, w_t) =\inner{\nabla_{\Sigma_t}u_\nu}{w_t}-\mathrm{II}_t(w_t,w_t)
\]
hold for such $t$, where $w_t := \nabla_{\Sigma_t} u$. Therefore, we have
\begin{align}\label{Eq: weighted slice}
\begin{split}
I(t):=\int_{\Sigma_t}(F_\delta)_\nu = &\int_{\Sigma_t}\bigg(
(2g+h')u_{\nu} + g'((u_\nu)^3 + 3(u_\nu)|w_t|^2)\\
&\hspace{35mm}-2g H_t(u_\nu)^2 - 2g\mathrm{II}_t(w_t,w_t)\bigg)\\
&+4 \int_{\Sigma_t} g\inner{\nabla_{\Sigma_t} u_\nu}{w_t},
\end{split}
\end{align}
with $g$, $h$, and their derivatives evaluated at $u + \delta$ (cf. \eqref{Eq: Fd pt diff jump}). 

We next justify taking the limits of \eqref{Eq: weighted slice} as $t$ approaches zero from either side. Choose $p>2(n+1)$ and exponents
\[
\frac{1}{2} < \gamma < \alpha < 1-\frac{n+1}{p}.
\]
As discussed previously, the first derivatives of $u$ (for instance, $u_\nu$) have $C^{0,\alpha}$ extensions up to $\Sigma$ from both sides of $\Sigma$. Therefore, after identifying $\Sigma_t$ with $\Sigma$, the restrictions of these derivatives to $\Sigma_t$ converge in $C^{0,\gamma}$, and hence in $H^{1/2}(\Sigma)$, as $t \to 0^\pm$. Thus $u_\nu$ converges to $u_\nu^\pm$ in $H^{1/2}$ as $t \to 0^\pm$, and $\nabla_{\Sigma_t} u_\nu$ converges in $H^{-1/2}$. The vector field $g(u+\delta)w_t$ also converges in $H^{1/2}$. The last integral in \eqref{Eq: weighted slice}, interpreted as the $H^{-1/2},H^{1/2}$ pairing, therefore has a limit. All the other terms converge directly. Consequently, $I(t)$ converges to two limits $I(0^\pm)$ as $t \to 0^\pm$. These limits are given by \eqref{Eq: weighted slice} with the corresponding one-sided derivatives. 

Subtracting the two limits, cancelling the $\mathrm{II}$ term and using $u_\nu^- - u_\nu^+ = \sigma$, we obtain 
\begin{align}\label{Eq: weighted Fd diff}
\begin{split}
I(0^-) - I(0^+) =\int_\Sigma&\sigma\big(2g+h'-2gH(u_\nu^- + u_\nu^+)\\
&\qquad+g'(|u_\nu^-|^2+u_\nu^-u_\nu^++|u_\nu^+|^2+3|w|^2)\big)
+4g\inner{w}{\nabla_\Sigma\sigma},
\end{split}
\end{align}
where $H = H_0$ is the mean curvature (cf. \eqref{Eq: Fd diff jump}). Arguing now as in the proof of Lemma~\ref{Lem: Lap Fd bound}, we obtain
\[
\mathbf\Delta F_\delta(M\setminus\Sigma) = I(0^-) - I(0^+). 
\]

We now bound the right side of \eqref{Eq: weighted Fd diff}. Set
\[
\rho:= u_\nu^- + u_\nu^+, \quad k:=-g'>0.
\]
Since $u_\nu^--u_\nu^+=\sigma$, we have
\[
|u_\nu^-|^2+u_\nu^-u_\nu^++|u_\nu^+|^2 = \frac{3}{4} \rho^2+\frac{1}{4} \sigma^2.
\]
On $\Sigma_+$, completing squares gives
\[
\begin{aligned}
-2\sigma gH\rho - \frac{3}{4} \sigma k \rho^2
& = -\frac{3}{4}\sigma k\bigg(\rho+\frac{4gH}{3k}\bigg)^2
+\frac{4}{3}\sigma\frac{g^2}{k}H^2,\\
-3\sigma k|w|^2 + 4g\inner{w}{\nabla_\Sigma \sigma}
&=-3\sigma k\bigg|w-\frac{2g}{3\sigma k}\nabla_\Sigma\sigma
\bigg|^2 + \frac{4}{3}\frac{g^2}{k} \frac{|\nabla_\Sigma\sigma|^2}{\sigma}.
\end{aligned}
\]
Since $g$ is chosen so that $g^2/(-g') = g^2/k \le 2s$, the sum of these terms is at most
\[
\frac{4}{3}\sigma\frac{g^2}{k}H^2+ \frac{4}{3}\frac{g^2}{k} \frac{|\nabla_\Sigma\sigma|^2}{\sigma} \le \frac{8}{3}s\left(\sigma H^2+ \frac{|\nabla_\Sigma\sigma|^2}{\sigma}\right).
\]

It remains to bound
\[
\sigma\bigg(2g+h'+\frac{1}{4}\sigma^2 g'\bigg).
\]
If $u+\delta \le s^2$, set $z=\sigma/\sqrt{u+\delta}$. The preceding expression is
\[
3z - \frac{1}{8}z^3 \le 4\sqrt2.
\]
If $u+\delta > s^2$, then $h'=2/s-g$ and $g \le 1/s$. Dropping the nonpositive term involving $g'$ gives
\[
\sigma \bigg(2g+h'+\frac{1}{4}\sigma^2 g'\bigg) \le \sigma\bigg(g+\frac{2}{s}\bigg) \le \frac{3\sigma}{s}.
\]
Integrating the obtained bounds now proves the lemma.
\end{proof}

The preceding estimate gives the following weighted version of Theorem~\ref{Thm: main}. The argument is the same with minor changes, so we omit it. We note that unlike Section~\ref{Sec: Willmore}, the roles of $\sigma$ and $s$ are decoupled and $u$ (and thus $\Omega$) does not depend on $s$, which enters only as a parameter in our estimates. 

\begin{Lem}\label{Lem: var per bound}
There exists a universal constant $c > 0$ such that, for any $s > 0$,
\begin{equation}\label{Eq: var per bound}
\Vol(\Omega) = \int_\Sigma \sigma, \qquad 
\Per(\Omega) \le c\bigg(|\Sigma_+|+s\int_{\Sigma_+} \bigg(\sigma H^2 + \frac{|\nabla_\Sigma\sigma|^2}{\sigma} \bigg)+s^{-1}\int_\Sigma\sigma
\bigg).
\end{equation}
\end{Lem}

\begin{Lem}\label{Lem: support inequality}
There exists $c_n>0$, depending only on $n$, such that every nonzero $f\in C^\infty(\Sigma)$ satisfies
\begin{equation}\label{eq:fk}
E_f\ge c_n\theta^{2/n}A_f^{-2/n}B_f,
\end{equation}
where
\[
A_f := |\{f\ne0\}|,\quad
B_f := \int_\Sigma f^2,\quad
E_f := \int_\Sigma \big(|\nabla_\Sigma f|^2 + H^2f^2\big).
\]
\end{Lem}

\begin{proof}
Set
\[
\widetilde f:=\left(\frac{A_f}{B_f}\right)^{1/2}f.
\]
Then
\[
A_{\widetilde f } = A_f,\quad
B_{\widetilde f} = A_f,\quad
E_{\widetilde f} = \frac{A_f}{B_f}E_f.
\]
For $s>0$, apply Lemma~\ref{Lem: var per bound} with $\sigma=s\widetilde f^2$. We have
\[
\frac{|\nabla_\Sigma\sigma|^2}{\sigma} = 4s|\nabla_\Sigma\widetilde f|^2
\]
on $\Sigma_+$. The resulting set consequently satisfies
\[
\Vol(\Omega) = sA_f,\quad \Per(\Omega)\le c\big(A_f + s^2E_{\widetilde f}\big)
\]
for a universal constant $c>0$. The isoperimetric inequality of \cite{B23} then gives
\begin{equation}\label{Eq: weighted isoperimetry}
(n+1)(\omega_{n+1}\theta)^{1/(n+1)}(sA_f)^{n/(n+1)} \le c\big(A_f+s^2E_{\widetilde f}\big).
\end{equation}
If $E_{\widetilde f}=0$, this contradicts $A_f>0$ as $s\to\infty$. We may therefore choose
\[
s = \bigg(\frac{A_f}{E_{\widetilde f}}\bigg)^{1/2}.
\]
Substituting in \eqref{Eq: weighted isoperimetry}, we obtain
\[
(n+1)(\omega_{n+1}\theta)^{1/(n+1)}A_f^{3n/(2(n+1))}E_{\widetilde f}^{-n/(2(n+1))} \le 2cA_f.
\]
Rearranging gives
\[
E_{\widetilde f} \ge c_n\theta^{2/n}A_f^{(n-2)/n}.
\]
Using $E_{\widetilde f}=(A_f/B_f)E_f$ proves \eqref{eq:fk}.
\end{proof}

\begin{proof}[Proof of Theorem~\ref{Thm: Michael-Simon}]
We first assume that $f\in C^\infty(\Sigma)$ is nonzero. Set
\[
p := \frac{2n}{n-2},\quad
a_j := |\{|f|>2^j\}|,\quad
f_j := \min\big((|f|-2^j)_+,2^j\big)
\quad (\text{for }j\in\Z).
\]
For any $j$ such that $a_j > 0$, we apply \eqref{eq:fk} to smooth approximations of $f_j$ whose nonzero sets lie in $\{|f|>2^j\}$. To construct them, choose smooth functions $0 \le q_{j,k} \le 1$, compactly supported in $(2^j,2^{j+1})$, that converge pointwise to one on that interval, and set
\[
f_{j,k}(x):=\int_0^{|f(x)|}q_{j,k}(t)\,\dd t.
\]
We have
\[
|\{f_{j,k} \ne 0\}| \le a_j, \quad \quad f_{j,k}\longrightarrow f_j \quad \text{in } W^{1,2}(\Sigma).
\]
Applying Lemma~\ref{Lem: support inequality} and passing to the limit yields
\[
E_{f_j} \ge c_n\theta^{2/n}a_j^{-2/n}
\int_\Sigma f_j^2  \ge c_n\theta^{2/n}2^{2j}a_{j+1}a_j^{-2/n}.
\]

By the Sobolev chain rule,
\[
|\nabla_\Sigma f_j|^2 = \mathbf{1}_{\{2^j<|f|<2^{j+1}\}}|\nabla_\Sigma f|^2
\]
almost everywhere. Moreover, for every $t\ge0$, we have
\[
\sum_{j\in\Z} \min \big((t-2^j)_+,2^j\big)^2
\le\sum_{\{j:2^j<t\}}2^{2j}
\le\frac{4}{3}t^2.
\]
Therefore,
\[
\sum_{j\in\Z} E_{f_j} \le \frac{4}{3}E_f.
\]
Combining this with the preceding lower bound, we obtain
\begin{equation}\label{Eq: dyadic energy}
\frac{4}{3} E_f \ge c_n\theta^{2/n} \sum_{\{j:a_j>0\}}2^{2j}a_{j+1}a_j^{-2/n}.
\end{equation}

To estimate this sum, write
\[
b_j:=2^{pj}a_j,\quad S:=\sum_{j\in\Z}b_j.
\]
Since $b_j \le 2^{pj}|\Sigma|$ for all $j$ and $b_j = 0$ for sufficiently large $j$, we have $0 < S < \infty$. The identity $p(1-2/n)=2$ gives
\begin{align*}
\sum_{\{j: a_j>0\}} 2^{2j} a_{j+1}a_j^{-2/n} &= 2^{-p} \sum_{\{j: b_j>0\}} b_{j+1}b_j^{-2/n}\\
&\ge 2^{-p} S^{-2/n} \sum_{\{j: b_j>0\}} b_{j+1}\\ 
&= 2^{-p} S^{1-2/n},
\end{align*}
where the inequality follows from $b_j \le S$. For the last equality, note that $b_{j+1}>0$ implies $b_j>0$, so all the nonzero terms in $S$ are accounted for. 

Finally, the layer-cake formula gives
\begin{align*}
\int_\Sigma |f|^p &= \sum_{j\in\Z} \bigg(\int_{2^j}^{2^{j+1}} pt^{p-1}|\{|f|>t\}|\,\dd t\bigg)\\
&\le (2^p - 1) \sum_{j\in\Z} 2^{pj} a_j = (2^p - 1) S. 
\end{align*}
Since $1-2/n=2/p$, this estimate and \eqref{Eq: dyadic energy} imply
\[
\bigg(\int_\Sigma |f|^p \bigg)^{2/p} \le c_n \theta^{-2/n} E_f,
\]
as required. The general inequality for $f \in W^{1,2}(\Sigma)$ follows from a standard approximation argument. 
\end{proof}

As an application, we prove the diameter estimate of Corollary~\ref{Cor: diam bound}. The argument uses the original strategy of Topping \cite{T08}, with the observation that an $L^2$ Michael--Simon inequality suffices to prove Lemma~\ref{Lem: small ball mean curv bound}. The latter observation is inspired by Zhang, who used an $L^2$ Sobolev inequality involving the scalar curvature to obtain diameter bounds in a closely related argument \cite{Z14}. 
\begin{Lem}\label{Lem: small ball mean curv bound}
For $n \ge 3$, there exists $c_n > 0$ such that for each $x \in \Sigma$, there exists $r_x > 0$ such that
\[
\int_{B^\Sigma_{r_x}(x)} |H|^{n-1} \ge c_n \theta r_x,
\]
where $B^\Sigma_{r_x}(x)$ denotes the ball of intrinsic radius $r_x$ centered at $x$ in $\Sigma$. 
\end{Lem}

\begin{proof}
By Theorem~\ref{Thm: Michael-Simon}, we have
\begin{equation*}
 \bigg(\int_\Sigma |f|^{2n/(n-2)}\bigg)^{(n-2)/n}
 \le c'_n\theta^{-2/n}\int_\Sigma
       \bigg(|\nabla_\Sigma f|^2+H^2 f^2\bigg).
\end{equation*}
Set $C := c'_n \theta^{-2/n}$. Choose $c_n > 0$ sufficiently small so that
\begin{equation}\label{Eq: cn choice}
c_n \theta < \omega_n, \quad 4c_n \theta  C \le 2^{-(n-1)} (c_n \theta)^{(n-2)/n}.
\end{equation}

For $x \in \Sigma$, let
\[
V_x(r) := |B^{\Sigma}_r(x)|. 
\]
Then 
\[
\lim_{r \downarrow 0} \frac{V_x(r)}{r^n} = \omega_n, \quad \lim_{r \to \infty} \frac{V_x(r)}{r^n} = 0. 
\]
By continuity, there exists a first radius $r_x > 0$ such that
\[
V_x(r_x) = c_n \theta r_x^n, \quad \quad V_x(r) > c_n \theta r^n \quad \text{for $0 < r < r_x$}. 
\]

Choose a Lipschitz cutoff function $\varphi$ on $\Sigma$ equal to one on $B^\Sigma_{r_x/2}(x)$ and vanishing outside $B^\Sigma_{r_x}(x)$, with
\[
0 \le \varphi \le 1, \quad |\nabla_{\Sigma} \varphi| \le \frac{2}{r_x}.
\]
We have
\begin{align*}
(c_n \theta)^{(n-2)/n} (r_x/2)^{n-2} &\le V_x(r_x/2)^{(n-2)/n}\\
&\le  C\bigg(\frac{4}{r_x^2} V_x(r_x) + \int_{B^{\Sigma}_{r_x}(x)} H^2\bigg)\\
&= 4c_n \theta C r_x^{n-2} + C \int_{B^{\Sigma}_{r_x}(x)} H^2\\
&\le (1/2)(c_n\theta)^{(n-2)/n}(r_x/2)^{n-2}+C \int_{B^{\Sigma}_{r_x}(x)} H^2
\end{align*}
where the first and third lines follow from our choice of $r_x$, the second line follows from the Michael--Simon inequality, and the last line follows from our choice of $c_n$ \eqref{Eq: cn choice}. Rearranging, we obtain
\[
 \int_{B^{\Sigma}_{r_x}(x)} H^2 \ge \frac{(c_ n \theta)^{(n-2)/n}}{2^{n-1}C}r_x^{n-2} \ge 4c_n \theta r_x^{n-2}, 
\]
where in the second inequality we used \eqref{Eq: cn choice}. By H\"older's inequality, we have
\[
\int_{B^{\Sigma}_{r_x}(x)} H^2 \le \bigg(\int_{B^{\Sigma}_{r_x}(x)}|H|^{n-1}\bigg)^{2/(n-1)} V_x(r_x)^{(n-3)/(n-1)}. 
\]
Combining the previous two inequalities with our choice of $r_x$, we obtain
\[
\int_{B^{\Sigma}_{r_x}(x)} |H|^{n-1} \ge 2^{n-1}c_n \theta r_x. \qedhere
\]
\end{proof}

\begin{proof}[Proof of Corollary~\ref{Cor: diam bound}]
Let $D = \diam(\Sigma)$ and let $\gamma:[0,D] \to \Sigma$ be a unit-speed minimizing geodesic realizing the diameter. By compactness, we may take a finite subcover $(B^{\Sigma}_{r_i}(x_i))_i$ of $\gamma$, where $x_i \in \gamma([0,D])$ and $r_{i} = r_{x_i}$ is given by Lemma~\ref{Lem: small ball mean curv bound}. By selecting balls in decreasing order of radius from this subcover and discarding any ball that intersects already selected balls, we obtain a subcollection $(B^{\Sigma}_{r_i}(x_i))_i$, after reindexing, such that the following hold:
\begin{enumerate}
    \item $B^\Sigma_{r_i}(x_i) \cap B^\Sigma_{r_j}(x_j) = \emptyset$ for $i \neq j$
    \item $\bigcup_i B_{3r_i}^{\Sigma}(x_i)$ covers $\gamma$. 
\end{enumerate}

Since $\gamma$ is a minimizing geodesic, the portion of $\gamma$ lying inside $B^{\Sigma}_{3r_i}(x_i)$ has length at most $6r_i$. Therefore
\[
D \le 6\sum_i r_i.  
\]
Applying Lemma~\ref{Lem: small ball mean curv bound}, we have
\begin{equation*}
    D \le \frac{6}{c_n} \theta^{-1} \sum_i \int_{B^{\Sigma}_{r_i}(x_i)} |H|^{n-1} \le \frac{6}{c_n} \theta^{-1} \int_{\Sigma} |H|^{n-1}. \qedhere
\end{equation*}

\end{proof}

\end{document}